\documentclass[a4paper,12pt]{article}
\usepackage{latexsym}

\DeclareSymbolFont{AMSb}{U}{msb}{m}{n}
\DeclareSymbolFontAlphabet{\mathbb}{AMSb}

\begin{document}

\bibliographystyle{plain}

\newcommand{\nc}{\newcommand}
\nc{\nt}{\newtheorem}
\nt{defn}{Definition}
\nt{lem}{Lemma}
\nt{pr}{Proposition}
\nt{theorem}{Theorem}
\nt{cor}{Corollary}
\nt{ex}{Example}
\nt{ass}{A}
\nt{step}{Step}
\nt{case}{Case}
\nt{note}{Note}
\nc{\bd}{\begin{defn}} \nc{\ed}{\end{defn}}
\nc{\blem}{\begin{lem}} \nc{\elem}{\end{lem}}
\nc{\bpr}{\begin{pr}} \nc{\epr}{\end{pr}}
\nc{\bth}{\begin{theorem}} \nc{\eth}{\end{theorem}}
\nc{\bcor}{\begin{cor}} \nc{\ecor}{\end{cor}}
\nc{\bex}{\begin{ex}}  \nc{\eex}{\end{ex}}
\nc{\bass}{\begin{ass}}  \nc{\eass}{\end{ass}}
\nc{\bstep}{\begin{step}}  \nc{\estep}{\end{step}}
\nc{\bcase}{\begin{case}}  \nc{\ecase}{\end{case}}
\nc{\bnote}{\begin{note}}  \nc{\enote}{\end{note}}
\nc{\prf}{{\bf Proof.} }
\nc{\eprf}{\hfill $\Box$ \newline}
\nc{\eop}{\hfill $\Box$}
\nc{\argmin}{\mathrm{argmin}}
\nc{\argmax}{\mathrm{argmax}}
\nc{\sgn}{\mathrm{sgn}}
\nc{\bak}{\!\!\!\!\!}
\renewcommand{\thefootnote}{\fnsymbol{}}
\nc{\Cov}{\mathrm{Cov}}
\nc{\Var}{\mathrm{Var}}

\newcommand\Binom[2]{\mbox{$\left(\!\!\!~^{~^{\textstyle
#1}}_{~_{\textstyle #2}}\right)$}}
\newcommand\binom[2]{\mbox{$\left(\!\!\!~^{~^{\scriptstyle
#1}}_{~_{\scriptstyle #2}}\right)$}}


\newcommand\approxin
  {\raisebox{-1ex}{ $\stackrel{\textstyle\in}{\scriptstyle\sim}$ }}

\renewcommand{\baselinestretch}{1.8}

\title{Deconvolution under Monotonicity Assumptions for Dependent Data}
\author{DRAGI ANEVSKI\\
{\em Centre for Mathematical Sciences, Lund University}}
\date{}
\maketitle
\noindent
{\bf ABSTRACT. We state limit distribution results for the isotonic inverse estimator of a distribution function when the data are disturbed by a random variable with a decreasing density. Three different dependence structures are considered: independent, weakly dependent and subordinated Gaussian long range dependent data, and the results are stated under mild conditions on the distribution function.}

\section{Introduction}
Assume we have observations $\{u_{i}\}_{i=1}^{n}$, satisfying 
\begin{eqnarray}
        u_{i}=t_{i}+s_{i}, \label{eq:PaCdeconv}
\end{eqnarray}
for $i=1,\ldots,n$, with $(t_{i},s_{i})$ an independent pair of nonnegative random variables, for each $i$. Suppose the sequence $\{t_{i}\}$ has an unknown marginal distribution function $F$, and $\{s_{i}\}$ has a known marginal probability density function $q$ which is decreasing on ${\mathbb R}^+$.
\par
 In van Es, Jongbloed and van Zuijlen \cite{Jongdeconv} the limit distribution is given for a certain estimator of $F$ at a fixed point $t_{0}>0$, for i.i.d. $\!$data $\{u_{i}\}$, and under the assumption that $F$ is differentiable at $t_{0}$ with $f=F'>0$ in a neighbourhood around $t_{0}$. The rate of convergence is $n^{-1/3}$ and the limit random variable is a nonlinear functional of a twosided standard Brownian motion $B$, namely
\begin{eqnarray}
        \argmin_{s\in{\mathbb R}} (s^{2}+B(s)),\label{eq:PaCargmin}
\end{eqnarray}
where we use the convention that  $\argmin_{s\in{\mathbb R}}x(s)$ denotes the infimum of all points at which the minimum of $x$ is attained.
This limit distribution turns up in a whole class of nonparametric problems for independent data, such as isotonic regression and  nonparametric maximum likelihood estimation (NPMLE) of monotone densities, see Anevski and  H\"ossjer \cite{AneHo} and references therein. The estimator proposed in van Es, Jongbloed and van Zuijlen \cite{Jongdeconv} is an ad hoc estimator using the empirical distribution function as a preliminary estimator of the marginal  distribution function of $\{u_{i}\}$. We will prove limit results also for dependent data, as well as when using a smoothed empirical distribution function. 
\par
In the independent data case the NPMLE of $F$ has been obtained in Groeneboom and Wellner \cite{GroWe}, where also a conjecture is presented on the limit distribution of the NPMLE; the limit distribution of the ad hoc estimator proposed in van Es, Jongbloed and van Zuijlen \cite{Jongdeconv} corresponds with this conjectured result. Related to this problem is the case when $q$ is the exponential density. For that case Vardi \cite{Vardi89} relates the NPMLE of $F$ to estimation in the more general multiplicative censoring model, Groeneboom and Wellner \cite{GroWe} also treat this case, and in Jongbloed \cite{Jongexp} it is proved that the NPMLE is first order asymptotically equivalent to the estimator proposed in van Es, Jongbloed and van Zuijlen \cite{Jongdeconv}. Also related is the case when $q$ is a uniform density, for which case van Es and van Zuijlen \cite{EsZuij} states the limit distribution. In all these cases the rate of convergence is $n^{-1/3}$ and the limit random variable is $(\ref{eq:PaCargmin})$.
\par
 We will derive the limit distribution results in van Es, Jongbloed and van Zuijlen \cite{Jongdeconv}, but under much more general assumptions, and we will relax the conditions in three ways. Firstly the assumption on $F$ is that, for some $1<p<\infty, A>0$ and with $\bar{F}$ the primitive function of $F$,
\begin{eqnarray}
      \delta^{-p}(\bar{F}(t_{0}+s\delta)-\bar{F}(t_{0})-F(t_{0})s\delta)&\rightarrow& A |s|^{p},\label{eq:PaCintro111}
\end{eqnarray}
as $\delta\rightarrow 0$, uniformly for $s$ on compact intervals; the result in van Es, Jongbloed and van Zuijlen \cite{Jongdeconv} corresponds to the special case $p=2$, when $A=f(t_{0})/2$. Secondly and more interestingly, we will derive the results under general dependence assumptions, with applications to weakly dependent $\phi-$mixing and subordinated Gaussian long range dependent data, and we will present the limit distributions for these cases. The limit distributions for independent and $\phi-$mixing data are identical, whereas the limit distribution in the long range dependent case is simpler, and is due to the fact that $B$ in $(\ref{eq:PaCargmin})$ is replaced by a stochastic process which is degenerate, in the sense that it is a product of a random variable and a deterministic function. This will give us a limit random variable which is Gaussian for some cases and more complicated for others. And finally we will derive results for smoothed estimators and we will present results for an ad hoc estimate using a kernel estimate of the distribution function, with results for independent and weakly dependent data. In that case however, the condition $(\ref{eq:PaCintro111})$ on the distribution function  has to be replaced by a similar one on the smoothed $F$.
\par
We would also like to mention recent interesting results on Bayesian nonparametric methods for this deconvolution problem, in the case of independent data, by Gili and Jongbloed \cite{gili.jongbloed.2006}
\par
The results in this article depend on limit distributions for rescaled empirical processes for independent and dependent data, summarized e.g. in Anevski and H\"ossjer \cite{AneHo}, and on a certain truncation result for the greatest convex minorant functional established in Anevski and  H\"ossjer \cite{AneHo}.
\par
The paper is organized as follows: In Section 2 we define the independent, weakly dependent  and subordinated Gaussian long range dependent cases. In Section 3 we state the limit distribution results for the estimators in the different dependence cases and with/without smoothing. The appendix contains all proofs as well as some results for the rescaled empirical processes in the three dependence cases treated. Throughout the paper we use the convention to refer to e.g. $\!$assumption ${\bf A1}$ in Anevski and  H\"ossjer \cite{AneHo} with ${\bf B1}$.
\section{Limit distributions of rescaled empirical processes}
If $I\subset {\mathbb R}$ is an arbitrary interval, we define $D(I)$ as the set of real valued right continuous functions with left hand limits  on $I$. $D(I)$ is equipped with the supnorm metric when $I$ is compact, and $D(-\infty,\infty)$ with the supnorm metric on compact intervals. We use the  $\sigma-$algebra generated by the open balls in this metric, cf. $\!$Pollard \cite{Pollard}, to avoid measurability problems.
\par
Assuming that $\{u_{i}\}_{i=1}^{n}$ is a stationary sequence of random variables satisfying $(\ref{eq:PaCdeconv})$ with marginal distribution function 
\begin{eqnarray}
       G&=&F\ast q,\label{eq:Gdef}
\end{eqnarray}
 the
empirical distribution function is defined as
\begin{eqnarray}
 G_{n}(t)&=&\frac{1}{n}\sum_{i=1}^{n} 1_{\{u_{i}\leq t\}}=G(t)+G_{n}^{0}(t).\label{eq:PaCempirical}
\end{eqnarray}
where
\begin{eqnarray}
  G_{n}^{0}(t)&=&\frac{1}{n}\sum_{i=1}^{n}(1_{\{u_{i}\leq t\}}-G(t)),\label{eq:PaCgn0}
\end{eqnarray}
is the centered empirical process. The function $G_{n}$ is right continuous with left hand limits, and thus $G_{n}$ belongs to the space $D(-\infty,\infty)$. 
\par
Consider an arbitrary scaling sequence $\{\delta_{n}\}$ such that $\delta_{n}\downarrow 0$ and $n\delta_{n}\uparrow \infty$ as $n\rightarrow\infty$. Define the centered empirical process locally around $t_{0}$ on a scale $\delta_{n}$ as
\begin{eqnarray*}
w_{n,\delta_{n}}(s;t_{0})&=&\sigma_{n,\delta_{n}}^{-1}n(G_{n}^{0}(t_{0}+s\delta_{n})-G_{n}^{0}(t_{0}))\\
&=&\sigma_{n,\delta_{n}}^{-1}\sum_{i=1}^{n}(1_{\{u_{i}\leq t_{0}+s\delta_{n}\}}-1_{\{u_{i}\leq t_{0}\}}-G(t_{0}+s\delta_{n})+G(t_{0})),
\end{eqnarray*}
where
\begin{eqnarray}
  \sigma_{n,\delta_{n}}^{2}&=&\mbox{Var}(n(G_{n}^{0}(t_{0}+\delta_{n})-G_{n}^{0}(t_{0})))\nonumber \\
   &=&\mbox{Var}(\sum_{i=1}^{n}(1_{\{t_{0} < u_{i}\leq t_{0}+\delta_{n}\}}-G(t_{0}+\delta_{n})+G(t_{0}))).\label{eq:PaCtrekant}
\end{eqnarray}
Note that, under the restrictions put on $F$ below (cf. $\!{\bf A1}$ and ${\bf A2}$), $G_{n}$ will be supported on $[0,\infty)$, and thus the rescaled process $w_{n,\delta_{n}}$ will belong to $D(J_{n,t_{0}})$ for a growing interval $J_{n,t_{0}}=[-\delta_{n}^{-1}t_{0},\infty)$. However, by an appropriate extrapolation of $w_{n,\delta_{n}}$ we obtain $w_{n,\delta_{n}}\in D(-\infty,\infty)$, cf. $\!$Anevski and  H\"ossjer \cite{AneHo}.
\par
We state three results (Lemma 1,2 and 3) in the appendix, which are proved in Anevski and  H\"ossjer \cite{AneHo}, stating  the limit distribution result
\begin{eqnarray}
 w_{n,\delta_{n}}&\stackrel{\cal L}{\rightarrow}&w,\label{eq:PaClimitres}
\end{eqnarray}
on $D(-\infty,\infty)$, as $n\rightarrow\infty$, for independent, weakly dependent and subordinated Gaussian long range dependent data $\{u_{i}\}$ respectively, and various limit processes $w$.
\par
As proved in Lemma 1, for the independent data case, $(\ref{eq:PaClimitres})$ applies with $w=B$ a twosided standard Brownian motion.
\par
For weakly dependent data, we use mixing conditions. Define the $\sigma$-algebras ${\cal 
  F}_{k}=\sigma\{u_{i}: i\leq k\},\;\bar{{\cal  F}}_{k}=\sigma\{u_{i}:i\geq k\}$. Then the sequence of random variables $\{u_{i}\}$ is said to be $\phi$-mixing if there is a function $\phi(i)\rightarrow 0$ as $i\rightarrow \infty$, such that, almost surely, 
\begin{eqnarray}
 \sup_{A\in \bar{{\cal F}}_{n}}|P(A|{\cal 
  F}_{0})-P(A)|&\leq&\phi(n), \forall  n\geq 1.\nonumber 
\end{eqnarray}
Lemma 2 in the appendix states that $(\ref{eq:PaClimitres})$ holds for mixing data with $w=B$ a twosided standard Brownian motion.
\par
To define long range dependent subordinated Gaussian data, assume $\{\xi_{i}\}_{i\geq 1}$ is a stationary Gaussian process with mean zero and covariance function $\Cov(k)=E(\xi_{i}\xi_{i+k})$ such that $\Cov(0)=1$ and $\Cov(k)=k^{-d}l_{0}(k)$, where $l_{0}$ is a function slowly varying at infinity, and $0<d<1$ is fixed. Let $l:{\mathbb R}\mapsto {\mathbb R}$ be a measurable function and define $u_{i}=l(\xi_{i})$. Let $G$ and $G_{n}$ be the distribution and empirical distribution functions defined in $(\ref{eq:Gdef})$ and $(\ref{eq:PaCempirical})$, respectively. For a fixed $t$ expand the function $1_{\{u_{1}\leq t\}}-G(t)$ in Hermite polynomials
\begin{eqnarray}\label{eq:PaC1a}
     1_{\{u_{1}\leq t\}}-G(t)&=&\sum_{k=r(t)}^{\infty}\frac{1}{k!}\eta_{k}(t)h_{k}(\xi_{1}).
\end{eqnarray}
The function $h_{k}$ is the Hermite polynomial of order $k$,
\begin{eqnarray}\label{eq:PaC1b}
\eta_{k}(t)=E[(1_{\{l(\xi_{1})\leq t\}}-G(t))h_{k}(\xi_{1})]=\int (1_{\{l(u)\leq t\}}-G(t))h_{k}(u)\phi(u)\,du, \nonumber
\end{eqnarray}
is the  $L^{2}(\phi)$-projection of $1_{\{l(\xi_{1})\leq t\}}-G(t)$ on $h_{k}$, and $r(t)$ is the first non-zero coefficient in the expansion $(\ref{eq:PaC1a})$.
\par
Let $t$ vary and define the Hermite rank of the functions $\{1_{\{l(\cdot)\leq t\}}-G(t):t\in {\mathbb R}\}$ as $r=\inf_{t}r(t)$. Assume that $0<d<1/r$. Then the sequence $\{1_{\{u_{i}\leq t\}}-G(t)\}_{i\geq 1}$ exhibits long range dependence, and $\sigma_{n}^{2}=$Var$(\sum_{i=1}^{n}h_{r}(\xi_{i}))= n^{2-rd}l_{1}(n)(1+o(1))$, where, from Taqqu \cite{Taqqu1}, $l_{1}(k)=2r!/l_{0}(k)^{r}((1-rd)(2-rd))$.
\par
From Theorem 1.1 in Dehling and Taqqu \cite{DehlingTaqqu}, under the above assumptions, it follows that
\begin{eqnarray}
\sigma_{n}^{-1}n G_{n}^{0}(t)\stackrel{\cal L}{\rightarrow} \frac{\eta_{r}(t)}{r!}z_{r}, \label{eq:DehlingTaqqu}
\end{eqnarray}
in $D[0,\infty]$ equipped with the supnorm-metric, and $z_{r}$ a
random variable. In particular the random variable $z_{r}$ is standard Gaussian for $r=1$. 
\par
Since the limit process in $(\ref{eq:DehlingTaqqu})$ is a deterministic function times a random variable, the result of Lemma 3 in the appendix, stating that the process $w$ in $(\ref{eq:PaClimitres})$ is a linear function with random slope, is not surprising.

\section{Limit distributions of the estimators}
Assume we have deconvolution data as in $(\ref{eq:PaCdeconv})$.
For the unknown distribution function $F$ we make the following assumption:
\bass
$F$ is supported on $[0,\infty)$.
\eass
\bass
For a fixed $1<p<\infty$,
\begin{eqnarray*}
  \delta^{-p}(\bar{F}(t_{0}+s\delta)-\bar{F}(t_{0})-F(t_{0})s\delta) &\rightarrow& A|s|^{p},
\end{eqnarray*}
as $\delta\rightarrow 0$, uniformly for $s$ on compact sets, for some constant $A>0$ and with $\bar{F}(t)=\int_{-\infty}^{t}F(u)\,du$.
\eass
The special case $p=2$ corresponds to $F$ being differentiable at $t_{0}$ with positive derivative $f(t_{0})=2A$ and this is also the case covered in van Es, Jongbloed and van Zuijlen \cite{Jongdeconv}. 
\par
For the known density $q$ we make the following assumption.
\bass \label{ass:kcond}
The function $q$ is decreasing, continuous and piecewise $C^{2}$ on the positive reals, with the points of discontinuity $\{a_{i}\}_{i=1}^{m}$ of $q'$ a finite set. Furthermore $q$ has finite second moment, $-\infty<q'(0+)<0$ and
\begin{eqnarray*}
     \sum_{i=0}^{m}\int_{a_{i}}^{a_{i+1}}|q''(s)|\,ds &<&\infty,
\end{eqnarray*}
with $a_{0}=0$ and for any finite $a_{m+1}>a_{m}$.
\eass
Note that under ${\bf A3}$ it follows that $g=G'$ exists. Furthermore under ${\bf A3}$ it can be shown that there is a uniquely defined solution $\rho$ to the integral equation
\begin{eqnarray}
\int_{0}^{t}\rho(t-s)q(s)\,ds&=&t1_{\{t\geq 0\}},  \label{eq:integraleq1}
\end{eqnarray}
which is equivalent to
\begin{eqnarray}\label{eq:PaC2.2.a}
\rho(t)=q(0)^{-1}[1-\int_{0}^{t}\rho(t-s)q'(s)\,ds],
\end{eqnarray}
cf.  $\!$equation (4.3) in Jongbloed \cite{Jongbloed}. 
\par
Next we state some simple properties of the function $\rho$.
\bpr The function $\rho$ defined by $(\ref{eq:PaC2.2.a})$ is increasing, strictly positive, two times continuously differentiable outside of the finite set of discontinuities of $q'$, 
\begin{eqnarray}
  \lim_{t\rightarrow 0}\rho(t)&=&q(0)^{-1}, \label{eq:PaClimr}
\end{eqnarray}
and
\begin{eqnarray}
   \lim_{t\rightarrow \infty} \frac{\rho(t)}{t}&=& 1.\label{eq:PaClimr2}
\end{eqnarray}
\epr
Cf. $\!$ Lemmas 4.1, 4.2 and 4.3 in Jongbloed \cite{Jongbloed} for a proof.
\bpr
${\bf A3}$ implies that $\rho'$ is of bounded variation on compact intervals.
\epr
Cf. the appendix for a proof.
\par
From $(\ref{eq:integraleq1})$ it follows that
\begin{eqnarray*}
\rho\ast dG(t)&=&\rho\ast q* dF(t)=\int_{0}^{t}F(s)\,ds=:x(t).
\end{eqnarray*}
Since $F$ is a distribution function, $x$ is a convex function. In van Es, Jongbloed and van Zuijlen \cite{Jongdeconv} it was proposed to use the slope of $T(x_{n})$ as an estimator of $F$,  where $x_{n}=\rho\ast dG_{n}$, $G_{n}$ is the empirical distribution function defined in $(\ref{eq:PaCempirical})$, and $T$ is the greatest convex minorant mapping, the slope of which satisfies
\begin{eqnarray*}
    T(y)'(t)&=&\max_{v\leq t}\min_{u\geq t}\frac{y(u)-y(v)}{u-v},
\end{eqnarray*}
cf. e.g. $\!$Robertson, Wright and Dykstra \cite{RobWriDyk}, (note that we use the convention $T(x)'(t)=T(x)'(t+)$). There is another interpretation of $T(x_{n})'$. Namely, if $x_{n}'$ is any piecewise continuous function with compact support $K$, then $T(x_{n})'$ is a solution to the regression problem 
\begin{eqnarray*}
        T(x_{n})'&=&\argmin_{v\in{\cal F}}\int_{0}^{\infty}(x_{n}'(u)-v(u))^{2}\,du,
\end{eqnarray*}
where ${\cal F}$ is the space of increasing functions on ${\mathbb R}^{+}$ with support $K$, cf. $\!$Robertson, Wright and Dykstra \cite{RobWriDyk}.  
\par
As estimators of $G$, we will use both the empirical distribution function and a smoothed version of it, and we will note that $x_{n}'$ is  piecewise continuous in the first case and continuous (cf. $\!$van Es, Jongbloed and van Zuijlen \cite{Jongdeconv}) in the second. Thus in both cases $T(x_{n})'$ is a projection of $x_{n}'$ on the convex cone ${\cal F}$.
\subsection{The empirical distribution function as a preliminary estimator}

Let $G_{n}$ be as defined in $(\ref{eq:PaCempirical})$. Then
\begin{eqnarray}
        x_{n}(t)&=&x_{b,n}(t)+v_{n}(t),\;t\geq 0,\label{eq:PaCPROC}
\end{eqnarray}
with
\begin{eqnarray}
        x_{n}(t)&=&\int_{0}^{t} \rho(t-u)\,dG_{n}(u),\label{eq:PaCxn}\\
        x_{b,n}(t)&=&\int_{0}^{t} \rho(t-u)\,dG(u),\nonumber\\
        v_{n}(t)&=&\int_{0}^{t} \rho(t-u)\,dG_{n}^{0}(u).\nonumber
\end{eqnarray}
Given a sequence $d_{n}\downarrow 0$ we can rescale the stochastic part of $x_{n}$ locally around an interior point $t_{0}$ of $J=[0,\infty)$ according to
\begin{eqnarray*}
    \tilde{v}_{n}(s;t_{0})=d_{n}^{-p}(v_{n}(t_{0}+sd_{n})-v_{n}(t_{0})),
\end{eqnarray*}
for $s\in J_{n,t_{0}}=d_{n}^{-1}(J-t_{0})$ and a fixed $1<  p <\infty$, thus obtaining  $\tilde{v}_{n}(\cdot;t_{0})\in D(J_{n,t_{0}})$. As noted in the Section 2, $\tilde{v}_{n}$ can be extrapolated to a function in $D(-\infty,\infty)$.

\par
The next theorem is a generalization of a limit distribution result for independent data in van Es, Jongbloed and van Zuijlen \cite{Jongdeconv}, and corresponding to the case $p=2$ with our notation.
\bth${\bf[ Independent\; and \;mixing\;data]}$
Assume $F$ satisfies ${\bf A1}$ and ${\bf A2}$. Define $x_{n}(t)$ in $(\ref{eq:PaCxn})$ with $G_{n}$ as in $(\ref{eq:PaCempirical})$ and $\hat{F}_{n}(t)=T(x_{n})'(t)$. Assume $\{u_{i}\}_{i\geq 1}$ satisfies $(\ref{eq:PaCdeconv})$ and ${\bf A3}$. Further, if either of
\begin{eqnarray*}
   (i)&&\mbox{$\{u_{i}\}_{i\geq 1}$ is an independent sequence,}\\
  (ii)&&\mbox{$\{u_{i}\}_{i\geq 1}$ is a mixing sequence satisfying the assumptions in Lemma 2},
\end{eqnarray*}
hold, then
\begin{eqnarray*}
   (\frac{q(0)}{Ag(t_{0})^{p-1}})^{\frac{1}{2p-1}}\,n^{\frac{p-1}{2p-1}}(\hat{F}_{n}(t_{0})-F(t_{0}))&\stackrel{\cal L}{\rightarrow}& T[|s|^{p}+B(s)]'(0),
\end{eqnarray*}
as $n\rightarrow\infty$, with $B$ a  twosided standard Brownian motion, and $A$ defined in ${\bf A2}$.
\eth
\par
Note that in the case $p=2$ it is possible to rewrite the limit random variable as
\begin{eqnarray*}
T(s^{2}+B(s))'(0)&=&2\,\argmin(s^{2}+B(s)),
\end{eqnarray*}
cf. $\!$Corollary 1 of Anevski and  H\"ossjer \cite{AneHo}.
\\
\\
\par
The next result is a limit result for the deconvolution estimator $\hat{F}_{n}$ when the sequence $\{u_{i}\}$ in $(\ref{eq:PaCdeconv})$ is a long range dependent subordinated Gaussian sequence, as defined in Section 2. More specifically  the error sequence  $\{s_{i}\}$ could be an independent sequence and the $\{t_{i}\}$ long range dependent or vice versa, or both sequences could be long range dependent.
\bth$[{\bf Long\;range\;dependent\;sequence}]$ Assume $u_{i}=g(\xi_{i}), i\geq 1$ is a long range dependent subordinated Gaussian sequence satisfying $(\ref{eq:PaCdeconv})$ and ${\bf A3}$, with marginal distribution function $F$ of $t_{i}$ satisfying ${\bf A1}$ and ${\bf A2}$ with $p>3/2$. Assume that the Hermite rank $r$ and measure of correlation $d$ satisfy either of
\begin{eqnarray*}
     (i)&&r<p-1\;\;\mbox{and}\;\; d<\frac{p-1}{pr},\\
     (ii)&& p-1\leq r< 2(p-1)\;\; \mbox{and} \;\; d<\min(\frac{p-1}{pr},\frac{1}{1+r}).
\end{eqnarray*}
Then if $x_{n}(t)$ is defined in $(\ref{eq:PaCxn})$ with $G_{n}$ as in $(\ref{eq:PaCempirical})$ and $\hat{F}_{n}(t)=T(x_{n})'(t)$, we have 
\begin{eqnarray*}
    C^{-1}n^{rd/2}l_{1}(n)^{-1/2}(\hat{F}_{n}(t_{0})-F(t_{0}))&\stackrel{\cal L}{\rightarrow}&z_{r},
\end{eqnarray*}
as $n\rightarrow\infty$, with $C$ defined in $(\ref{eq:PaCpanikC})$ and $z_{r}$ in $(\ref{eq:DehlingTaqqu})$.
\eth 
\subsection{The kernel estimator as a preliminary estimator}
As an alternative to using the empirical distribution function $G_{n}$ as an estimator of $G$, we use a smoothed version of $G_{n}$. 
\par
Assume $k$ is a density with support in $[-1,1]$, and let $h=h(n)$ be the bandwidth, such that $h\downarrow 0$ and $nh\uparrow\infty$ as $n\rightarrow\infty$.  Define the kernel estimate of $G$ as
\begin{eqnarray}
     \hat{G}_{n}(t)&=&n^{-1}h^{-1}\sum_{i=1}^{n}\int_{-\infty}^{t}k(\frac{u-u_{i}}{h})\,du\nonumber \\ 
&=&n^{-1}\sum_{i=1}^{n} K(\frac{t-u_{i}}{h})\label{eq:PaCsmoothkernel}=G_{b,n}(t)+\hat{G}_{n}^{0}(t),
\end{eqnarray}
with $G_{b,n}(t)=h^{-1}\int k((t-u)/h) G(u)\,du,\;\hat{G}_{n}^{0}(t)=h^{-1}\int k((t-u)/h) G_{n}^{0}(u)\,du,$ $G_{n}^{0}$ defined in $(\ref{eq:PaCgn0})$, and $K(t)=\int_{-\infty}^{t}k(u)\,du$ being the primitive of $k$. 
\par
The smoothed centered empirical process is defined locally around $t_{0}$ on a scale $\delta_{n}$ as
\begin{eqnarray*}
        \hat{w}_{n,\delta_{n}}(s,t_{0})&=&\hat{\sigma}_{n,\delta_{n}}^{-1}n(\hat{G}_{n}^{0}(t_{0}+s\delta_{n})-\hat{G}_{n}^{0}(t_{0}))\\
        &=&\hat{\sigma}_{n,\delta_{n}}^{-1}n \int k(u)({G}_{n}^{0}(t_{0}+s\delta_{n}-uh)-{G}_{n}^{0}(t_{0}-uh)) \,du\\
        &=&\frac{\sigma_{n,\delta_{n}}}{\hat{\sigma}_{n,\delta_{n}}} \int k(u) (w_{n,\delta_{n}}(s-u;t_{0})-w_{n,\delta_{n}}(-u;t_{0}))\,du,
\end{eqnarray*}
if $\delta_{n}=h$, where 
\begin{eqnarray}
\hat{\sigma}_{n,\delta_{n}}^{2}&=&\mbox{Var}(n(\hat{G}_{n}(t_{0}+\delta_{n})-\hat{G}_{n}(t_{0}))).\label{eq:sigmahatdef}
\end{eqnarray}
\par
Defining 
\begin{eqnarray}
c(k,w_{n,\delta_{n}})^{2}&=&\mbox{Var}(\int k(u) (w_{n,\delta_{n}} (1-u;t_{0}))-w_{n,\delta_{n}}(-u;t_{0}))\,du,\label{eq:ck_def}
\end{eqnarray}
the variances of the local smoothed and unsmoothed centered empirical processes are related as  $\hat{\sigma}^{2}_{n,\delta_{n}}=\sigma_{n,\delta_{n}}^{2} c(k,w_{n,\delta_{n}})^{2}$, cf. equations $(\ref{eq:PaCtrekant})$ and $(\ref{eq:sigmahatdef})$.
\par
Then the continuous mapping theorem implies that
\begin{eqnarray}
        \hat{w}_{n,\delta_{n}}(s,t_{0})&\stackrel{\cal L}{\rightarrow}& \frac{1}{c(k,w)}\int k(u)(w(s-u)-w(-u))\,du=:W(s),\label{eq:PaCwproc}
\end{eqnarray}
on $D(-\infty,\infty)$, as $n\rightarrow\infty$, e.g. under the assumptions in Lemma 1 and 2.
\par
Next define the smoothed preliminary estimator as
\begin{eqnarray}
        x_{n}(t)&=&\int_{0}^{t}\rho(t-u)\,d\hat{G}_{n}(u)=x_{b,n}(t)+v_{n}(t),\label{eq:PaCkernel}
\end{eqnarray}
where $ x_{b,n}(t)=\int_{0}^{t}\rho(t-u)\,d{G}_{b,n}(u)$ and $v_{n}(t)=\int_{0}^{t}\rho(t-u)\,d\hat{G}_{n}^{0}(u)$.
\par
We have to replace the assumption ${\bf A2}$ on $F$ by a restriction on $F$ smoothed:
\bass
For a fixed $1<p<\infty$,
\begin{eqnarray*}
     d_{n}^{-p}(x_{b,n}(t_{0}+sd_{n})-x_{b,n}(t_{0})-sd_{n}x_{b,n}'(t_{0}))&\rightarrow& \hat{A}|s|^{p}
\end{eqnarray*}
as $n\rightarrow \infty$, uniformly for $s$ on compact sets and for some constant $\hat{A}>0$.
\eass
Note that in the case $p=2$ we have $A=\hat{A}$, so then ${\bf A2}$ suffices, cf. also the discussion following the proof of Theorem 3 in the appendix.

\bth${\bf [Independent\;and\;mixing\;data]}$
 Assume $F$ satisfies ${\bf A1}$ and ${\bf A4}$. Define $x_{n}(t)$ as in $(\ref{eq:PaCkernel})$ with $\hat{G}_{n}$ as in $(\ref{eq:PaCsmoothkernel})$ and a differentiable kernel function $k$ and bandwidth $h=an^{-1/(2p-1)}$ and $\hat{F}_{n}(t)=T(x_{n})'(t)$. Let $\{u_{i}\}_{i\geq 1}$ be a sequence satifying $(\ref{eq:PaCdeconv})$ and ${\bf A3}$. Then if either of
\begin{eqnarray*}
   (i)&&\{u_{i}\}_{i\geq 1} \mbox{ is an independent sequence},\\
   (ii)&&\{u_{i}\}_{i\geq 1} \mbox{ is a mixing sequence satisfying the assumptions of Lemma 2},
\end{eqnarray*}
hold, we obtain
\begin{eqnarray*}
    a^{-p+1}n^{(p-1)/(2p-1)}(\hat{F}_{n}(t_{0})-F(t_{0}))    &\stackrel{\cal L}{\rightarrow}&T(\hat{A}|s|^{p}+\frac{a^{-p}g(t_{0})^{1/2}c(k,B)}{q(0)}W(s))'(0),
\end{eqnarray*}
as $n\rightarrow\infty$, with $W$ as in $(\ref{eq:PaCwproc}), w=B$, $c(k,B)$ defined in $(\ref{eq:ck_def})$ and $\hat{A}$ defined in ${\bf A4}$.
\eth
\bnote
The differentiablity restriction on $k$ can be loosened, for instance if $k$ is the rectangle kernel ${\bf B8}$ will follow from the LIL for Brownian motion, cf. $\!$Note 2 in Anevski and H\"ossjer \cite{AneHo}.
\enote
\bnote
There are other ways to choose the bandwidth. The choice $\delta_{n}=h$ is one of three possible; as shown in Anevski and  H\"ossjer \cite{AneHo} the limit of $\delta_{n}/h$ determines the limit distribution of $\hat{w}_{n,\delta_{n}}(s,t_{0})$. We refrain from stating and proving results on the other two cases $\lim_{n\rightarrow \infty}\delta_{n}/h=0$ and $\lim_{n\rightarrow \infty}\delta_{n}/h=\infty$, and refer the interested reader to Anevski and  H\"ossjer \cite{AneHo}.
\enote
\par
We refrain from stating results for long range dependent data, note however the discussion in Anevski and  H\"ossjer \cite{AneHo}.

\section{Appendix}
\prf (Proposition 2)
From Lemma 4.2 Jongbloed \cite{Jongbloed}, it follows that
\begin{eqnarray*}
    \rho'(a_{i}+)-\rho'(a_{i}-)&=&-\frac{b_{i}\rho(0)}{q(0)},
\end{eqnarray*}
where $b_{i}=q'(a_{i}+)-q'(a_{i}-)$, and
\begin{eqnarray*}
     \rho''(t)&=&-\frac{q'(0)}{q(0)}\rho'(t) -\frac{1}{q(0)}\sum_{i=1}^{m} b_{i} \rho'(t-a_{i}) -\frac{\rho(0)}{q(0)}q''(t)-\frac{1}{q(0)}\int_{0}^{t}\rho'(t-s)q''(s)\,ds,
\end{eqnarray*}
for $t>\max\{a_{1},\ldots,a_m\}$, which we can assume without loss of generality, and with $q'(0)$ denoting the right hand derivative $q'(0+)$. Thus
\begin{eqnarray*}
   \int_{0}^{c}|d\rho'(t)|&\leq&\frac{|q'(0)|+\sum_{i=1}^{m}|b_{i}|}{q(0)}(\rho(c)-\rho(0))+\frac{\rho(0)}{q(0)}\int_{0}^{c}|dq'(t)|\\
   &&+\frac{1}{q(0)}\int_{0}^{c}\int_{0}^{c-s}\rho'(v)\,dv |q''(s)|\,ds \\
   &\leq&\frac{|q'(0)|+\sum_{i=1}^{m}|b_{i}|+\int_{0}^{c}|q''(s)|\,ds}{q(0)}(\rho(c)-\rho(0))+\frac{\rho(0)}{q(0)}\int_{0}^{c}|dq'(t)|,
\end{eqnarray*}
for an arbitrary finite $c>\max\{a_1,\ldots,a_m\}$, which ends the proof.
\eop
\\
\\
The next three results are proved in Anevski and H\"ossjer \cite{AneHo} and state that the limit distribution result $(\ref{eq:PaClimitres})$ for the rescaled empirical process holds for different dependence structures of $\{u_{i}\}$.
\blem${\bf [Independent\;data]}$
Assume $\{u_{i}\}$ are independent, $g(t_{0})=G'(t_{0})$ exists and $\delta_{n}\downarrow 0,n\delta_{n}\uparrow \infty$ as $n\rightarrow\infty$. Then
\begin{eqnarray*}
  \frac{\sigma_{n,\delta_{n}}^{2}}{n\delta_{n}g(t_{0})}&\rightarrow& 1,
\end{eqnarray*}
and
\begin{eqnarray*}
  w_{n,\delta_{n}}(s;t_{0})&\stackrel{\cal L}{\rightarrow}&B(s),
\end{eqnarray*}
as $n\rightarrow\infty$, on $D(-\infty,\infty)$,  where $B$ is a twosided standard Brownian motion, and $\sigma^{2}_{n,\delta_{n}}$ is defined in $(\ref{eq:PaCtrekant})$.
\elem
\blem${\bf [Mixing\;sequences]}$
Assume the stationary sequence $\{u_{i}\}$ is $\phi$-mixing with $\sum_{i=1}^{\infty} i\phi^{1/2}(i)<\infty$, that $\delta_{n}\rightarrow 0,n\delta_{n}\rightarrow\infty$ as $n\rightarrow\infty$, $g(t_{0})=G'(t_{0})$ exists, as well as the joint density $g_{k}(s_{1},s_{2})$ of $(t_{1},t_{1+k})$ on $[t_{0}-\delta,t_{0}+\delta]^{2}$ for some $\delta>0$, and all $k\geq 1$. Assume also that we have the bound
\begin{eqnarray}
  \sum_{k=1}^{\infty}M_{k}&<&\infty, \nonumber
\end{eqnarray}
with $M_{k}=\sup_{t_{0}-\delta\leq s_{1},s_{2}\leq t_{0}+\delta} |g_{k}(s_{1},s_{2})-g(s_{1})g(s_{2})|$. Then
\begin{eqnarray}
  \frac{\sigma_{n,\delta_{n}}^{2}}{n\delta_{n}g(t_{0})}&\rightarrow& 1,\label{eq:PaC6.4}
\end{eqnarray}
and
\begin{eqnarray*}
  w_{n,\delta_{n}}(s;t_{0})&\stackrel{\cal L}{\rightarrow}&B(s),
\end{eqnarray*}
 as $n\rightarrow\infty$, on $D(-\infty,\infty)$, where $\sigma^{2}_{n,\delta_{n}}$ is defined in $(\ref{eq:PaCtrekant})$.
\elem
The next Lemma is a slight extension of a result in Anevski and H\"ossjer \cite{AneHo}, for which we include a complete proof.
\blem${\bf [Long\;range\;dependent\;data]}$
Assume $\{u_{i}\}$ are long range dependent as defined above with $0<d<1/r$. Define $\kappa_{1}=\min(d,1-rd)/2,\;\kappa_{2}=\min(2d,1-rd)/2$. Assume that $\delta_{n}\rightarrow 0$ as $n\rightarrow\infty$ and, for some $\epsilon>0$,
\begin{eqnarray*}
 \delta_{n}>>n^{-\kappa_{1}+\epsilon}&\mbox{if}& d\geq 1/(1+r),\\
 \delta_{n}>>n^{-\kappa_{2}+\epsilon}&\mbox{if}&0<d<1/(1+r).
\end{eqnarray*}
Then if $\eta_{r}$ and $G$ are differentiable at $t_{0}$ with $\eta_{r}'(t_{0})\ne 0$,
\begin{eqnarray}
  \sigma_{n,\delta_{n}}^{2}&\sim&\sigma_{n}^{2}(\frac{\eta'_{r}(t_{0})}{r!})^{2} \delta_{n}^{2} .\label{eq:PaC6.5}
\end{eqnarray}
\par
Furhermore, let $\phi_n^{(1)}$ and $\phi_n^{(2)}$ be deterministic sequences of functions such that  for every fixed integrable function $f$ and uniformly for $s$ in compact intervals
\begin{eqnarray*}
 \phi_n^{(1)}(s)&\rightarrow &1,\\
	   \int \phi_n^{(2)}(s,u) f(u) du&\rightarrow&  s \int \phi^{(2)}(u) f(u)du.
\end{eqnarray*}
Then
\begin{eqnarray}
&&\phi_n^{(1)}(s)w_{n,\delta_{n}}(s;t_{0})+\int \phi_n^{(2)}(s,u)n^{-1}\sigma_n G_n^0(u)du\\& &\stackrel{\cal L}{\rightarrow}s\Big{(}\mbox{sgn}(\eta_{r}'(t_{0}))+\int \phi^{(2)}(u) \frac{\eta_r(u)}{r!} du\Big{)} z_{r} \label{eq:PaC6.6}
\end{eqnarray}
as $n\rightarrow\infty$, on $D(-\infty,\infty)$, where $\sigma^{2}_{n,\delta_{n}}$ is defined in $(\ref{eq:PaCtrekant})$.
\elem
\prf 
We have
\begin{eqnarray*} 
  nG_{n}^{0}(t)&=&\eta_{r}(t)\sum_{i=1}^{n}\frac{h_{r}(\xi_{i})}{r!}+ \sigma_{n}S_{n}(t), 
\end{eqnarray*} 
where $S_{n}$ is given by
\begin{eqnarray*}
    S_{n}(t)&=&\sigma_{n}^{-1}\sum_{k=r+1}^{\infty}\frac{1}{k!}\eta_{k}(t)\sum_{i=1}^{n}h_{k}(\xi_{i}).
\end{eqnarray*}
Thus
\begin{eqnarray*} 
  n(G_{n}^{0}(t_{0}+\delta_{n})-G_{n}^{0}(t_{0}))&=&\delta_{n}(\eta'_{r}(t_{0})+o(1))\sum_{i=1}^{n}\frac{h_{r}(\xi_{i})}{r!} \\ 
&&+\sigma_{n}(S_{n}(t_{0}+\delta_{n})-S_{n}(t_{0})),
\end{eqnarray*} 
as $n\rightarrow\infty$. Therefore, to prove $(\ref{eq:PaC6.6})$ we have to show 
\begin{eqnarray*} 
  \mbox{Var}(S_{n}(t_{0}+\delta_{n})-S_{n}(t_{0}))&=&o(\delta_{n}^{2}), 
\end{eqnarray*} 
as $n\rightarrow\infty$. With $\tilde{\sigma}_{n}^{2}=\mbox{Var}(\sum_{i=1}^{n}h_{r+1}(\xi_{i}))$, for large enough $n$ 
\begin{eqnarray*} 
  \mbox{Var}(S_{n}(t_{0}+\delta_{n})-S_{n}(t_{0}))&\leq& 2( \mbox{Var}(S_{n}(t_{0}+\delta_{n}))+ \mbox{Var}(S_{n}(t_{0}))) \\ 
  &\sim&4\eta_{r+1}(t_{0})^{2}(\tilde{\sigma}_{n}/\sigma_{n})^{2}\leq n^{-2\kappa_{1}+\epsilon}, 
\end{eqnarray*} 
proving $(\ref{eq:PaC6.6})$ if $d\geq 1/(1+r)$, since then, by assumption,  $\delta_{n}>>n^{-\kappa_{1}+\epsilon}$.
\par
 If instead $d< 1/(1+r)$, define $\tilde{S}_{n}$ by 
\begin{eqnarray*} 
  \sigma_{n}S_{n}(t)&=&\frac{\eta_{r+1}(t)}{(r+1)!}\sum_{i=1}^{n}h_{r+1}(\xi_{i})+\tilde{\sigma}_{n}\tilde{S}_{n}(t), 
\end{eqnarray*} 
so that
\begin{eqnarray} 
|{S}_{n}(t_{0}+s\delta_{n})-{S}_{n}(t_{0})|&\leq &
\frac{\tilde{\sigma}_{n}}{\sigma_{n}} \Big{(}\frac{\sum_{i=1}^{n}h_{r+1}(\xi_{i})}{\tilde{\sigma}_{n}(r+1)!}|\eta_{r+1}(t_{0}+s\delta_{n})\nonumber \\
&& -\eta_{r+1}(t_{0})| +|\tilde{S}_{n}(t_{0}+s\delta_{n})-\tilde{S}_{n}(t_{0})|\Big{)} \label{eq:PaAsnutveck}
\end{eqnarray} 
Using the relations (cf. $\!$page 997 of Csörgö \& Mielniczuk \cite{CsoMiel_dens}) 
\begin{eqnarray} 
  (\eta_{r+1}(t_{0}+\delta_{n})-\eta_{r+1}(t_{0}))^{2}&\leq&(r+1)!(G(t_{0}+\delta_{n})- G(t_{0})),\label{eq:PaACM1}\\ 
  \tilde{\sigma}_{n}^{2}&\leq&\sigma_{n}^{2} n^{-d+\epsilon},\label{eq:PaACM2}\\ 
  \mbox{Var}(\tilde{S}_{n}(t))&\leq&n^{-2\kappa_{2}+d+\epsilon}, \nonumber
\end{eqnarray} 
which hold for large enough $n$, from $(\ref{eq:PaAsnutveck})$ we get 
\begin{eqnarray*} 
   &&\mbox{Var}(S_{n}(t_{0}+\delta_{n})-S_{n}(t_{0}))\\ &\leq&(\frac{\tilde{\sigma}_{n}}{\sigma_{n}})^{2}O[ \delta_{n}^{2}+ 4((\mbox{Var}(\tilde{S}_{n}(t_{0}+\delta_{n}))+\mbox{Var}(\tilde{S}_{n}(t_{0})))] \\ 
   &=&O(n^{-d+\epsilon}\delta_{n}^{2}+n^{-2\kappa_{2}+\epsilon})=o(\delta_{n}^{2}), 
\end{eqnarray*} 
as $n\rightarrow\infty$, since, by assumption,  $\delta_{n}>>n^{-\kappa_{2}+\epsilon}$. 
\par 
To prove $(\ref{eq:PaC6.6})$, notice that 
\begin{eqnarray*} 
  &&\phi_n^{(1)}(s)w_{n,\delta_{n}}(s;t_{0})+\int \phi_n^{(2)}(s,u)n^{-1}\sigma_n G_n^0(u)du\\
    &=& \Big{(} \phi_n^{(1)}(s)\frac{\eta_{r}(t_{0}+s\delta_{n})-\eta_{r}(t_{0})}{\delta_{n}|\eta_{r}'(t_{0})|}(1+o(1))+\int\phi_n^{(2)}(s,u) \frac{\eta_r(u)}{r!} du\Big{)}\sigma_{n}^{-1} \sum_{i=1}^{n}h_{r}(\xi_{i}) \\
  &+&\phi_n^{(1)}(s)c_{n}\delta_{n}^{-1}(S_{n}(t_{0}+s\delta_{n})-S_{n}(t_{0}))+\int \phi_n^{(2)}(s,u) S_n(u)du, 
\end{eqnarray*} 
where $c_{n}\rightarrow r!/|\eta'_{r}(t_{0})|$, as
$n\rightarrow\infty$. Since $\sigma_{n}^{-1}\sum_{i=1}^{n}
h_{r}(\xi_{i})\stackrel{\cal L}{\rightarrow} z_{r}$, and
\begin{eqnarray*}
\phi_n^{(1)}(s)\frac{\eta_{r}(t_{0}+s\delta_{n})-\eta_{r}(t_{0})}
 {\delta_{n}|\eta_{r}'(t_{0})|} +\int\phi_n^{(2)}(u) \frac{\eta_r(u)}{r!} du&\rightarrow&
 s\cdot\Big{(}\mbox{sgn}(\eta_{r}'(t_{0}))+\int \phi^{(2)}(u) \frac{\eta_r(u)}{r!} du\Big{)},
\end{eqnarray*}
uniformly on compacts, as $n\rightarrow\infty$, $(\ref{eq:PaC6.6})$ will follow if we establish
\begin{eqnarray} 
        \sup_{s\in{\mathbb R}}\delta_{n}^{-1}|S_{n}(t_{0}+s\delta_{n})-S_{n}(t_{0})|&\stackrel{P}{\rightarrow}& 0, \label{eq:PaATRIAN}\\
          \sup_{s\in{\mathbb R}}|S_{n}(s)|&\stackrel{P}{\rightarrow}& 0.
\end{eqnarray} 
as $n\rightarrow\infty$. \par
We first prove $(\ref{eq:PaATRIAN})$: If $d\geq 1/(1+r)$, then from formula $(2.2)$ in Csörgö \& Mielniczuk \cite{CsoMiel_dens}, we obtain
\begin{eqnarray*}
   \delta_{n}^{-1}|S_{n}(t_{0}+s\delta_{n})-S_{n}(t_{0})|&\leq& 2\delta_{n}^{-1} \sup_{t\in{\mathbb R}}|S_{n}(t)|\\
   &=&O_{P}(\delta_{n}^{-1}n^{-\kappa_{1}+\epsilon}),
\end{eqnarray*}
which proves $(\ref{eq:PaATRIAN})$, since $\delta_{n}>>n^{-\kappa_{1}+\epsilon}$. If $d< 1/(1+r)$, then from $(\ref{eq:PaAsnutveck}),(\ref{eq:PaACM1}),(\ref{eq:PaACM2})$ and formula $(2.3)$ in Csörgö \& Mielniczuk \cite{CsoMiel_dens}, we have
\begin{eqnarray*}
         \delta_{n}^{-1}|S_{n}(t_{0}+s\delta_{n})-S_{n}(t_{0})|&\sim& \delta_{n}^{-1}n^{-d/2+\epsilon}(\delta_{n}^{1/2}+O_{P}(n^{-\kappa_{2}+d/2+\epsilon})),
\end{eqnarray*}
as $\delta_{n}\rightarrow 0$. Since $\delta_{n}>>n^{-\kappa_{2}+\epsilon}$,
implying also $\delta_{n}>>n^{-d+\epsilon}$ and $(\ref{eq:PaATRIAN})$ holds.
\eop 

\blem
Suppose the assumptions of Lemma 1,2 or 3 are satisfied. Then
\begin{eqnarray*}
        \tilde{v}_{n}(s;t_{0})&\stackrel{\cal L}{\rightarrow}& \frac{1}{q(0)}B(s),
\end{eqnarray*}
for independent and weakly dependent data if $c_{n}=d_{n}^{-p}n^{-1}\sigma_{n,d_{n}}\rightarrow 1$, and
\begin{eqnarray*}
        \tilde{v}_{n}(s;t_{0})&\stackrel{\cal L}{\rightarrow}&C z_{r}\cdot s,
\end{eqnarray*} 
with
\begin{eqnarray}
     C&=&(\frac{\eta'_{r}(t_{0})}{q(0)r!}+\frac{\rho'(0)\eta_{r}(t_{0})}{r!}+\frac{1}{r!}\int_{0}^{t_{0}}\eta_{r}(u)\,d\rho'(t_{0}-u)), \label{eq:PaCpanikC}
\end{eqnarray}
for long range dependent data if $d_{n}^{-p+1}n^{-1}\sigma_{n}\rightarrow 1$, on $D(-\infty,\infty)$, as $n\rightarrow\infty$.
\elem
\prf
 The rescaled process is $\tilde{v}_{n}(s;t_{0})=I_{1}(s)+I_{2}(s)$, where 
\begin{eqnarray*}
        I_{1}(s)&=&d_{n}^{-p}\int_{t_{0}}^{t_{0}+sd_{n}} \rho(t_{0}+sd_{n}-u)\,dG_{n}^{0}(u),\\
        I_{2}(s)&=& d_{n}^{-p}\int_{0}^{t_{0}} (\rho(t_{0}+sd_{n}-u)-\rho(t_{0}-u))\,dG_{n}^{0}(u),
\end{eqnarray*}
if $s>0$ and
\begin{eqnarray*}
        I_{1}(s)&=&d_{n}^{-p}\int_{t_{0}}^{t_{0}+sd_{n}} \rho(t_{0}-u)\,dG_{n}^{0}(u),\\
        I_{2}(s)&=& d_{n}^{-p}\int_{0}^{t_{0}+sd_{n}} (\rho(t_{0}+sd_{n}-u)-\rho(t_{0}-u))\,dG_{n}^{0}(u),
\end{eqnarray*}
if $s<0$. Without loss of generality, we will only consider the case $s>0$.
\par
We will show that $I_{1}$ determines the limit distribution, while $I_{2}$ is asymptotically negligible for independent and weakly dependent data, and that $I_{1}$ and $I_{2}$ are  of the same asymptotic order for long range dependent data.
\par
We have
\begin{eqnarray}
        I_{1}(s)&=&d_{n}^{-p}\rho(\theta sd_{n})\int_{t_{0}}^{t_{0}+sd_{n}}\,dG_{n}^{0}(u)\nonumber\\
        &=&d_{n}^{-p}\rho(\theta sd_{n})(G_{n}^{0}(t_{0}+sd_{n})-G_{n}^{0}(t_{0})) \nonumber\\
        &=&c_{n}\rho(\theta sd_{n})w_{n,d_{n}}(s;t_{0}),\label{eq:PaCI1}
\end{eqnarray}
where the normalizing constant is
\begin{eqnarray*}
c_{n}&=&d_{n}^{-p}n^{-1}\sigma_{n,d_{n}},
\end{eqnarray*}
and for some $\theta=\theta(s,G_{n}^{0})$ such that $0\leq \theta \leq 1$. By the assumptions of the lemma,
\begin{eqnarray*}
                c_{n}\rightarrow\left\{ \begin{array}{ll}
                               1 , & \mbox{ independent and weakly dependent data}, \\
                                \frac{|\eta'_{r}(t_{0})|}{r!},&\mbox{ long-range dependent data} ,
                                       \end{array} \right.
\end{eqnarray*}
so that
\begin{eqnarray*}
                I_{1}(s)\stackrel{\cal L}{\rightarrow}\left\{ \begin{array}{ll}
                               \frac{B(s)}{q(0)} , & \mbox{ independent and weakly dependent data}, \\
                                \frac{\eta'_{r}(t_{0})}{r!q(0)}sz_{r},&\mbox{ long-range dependent data} .
                                       \end{array} \right.
\end{eqnarray*}
on $D(-\infty,\infty)$, as $n\rightarrow\infty$.
\par
Integration by parts and the fact that $G_{n}^{0}(0)=0$, yields
\begin{eqnarray*}
        I_{2}(s)&=&\tilde{c}_{n}\int_{0}^{t_{0}}\frac{\rho(t_{0}+sd_{n}-u)-\rho(t_{0}-u)}{d_{n}}\,dw_{n,1}(u;0)\\
        &=&\tilde{c}_{n}s\frac{\rho(sd_{n})-\rho(0)}{sd_{n}}w_{n,1}(t_{0};0)\\
        &&+\tilde{c}_{n}s\int_{0}^{t_{0}}\frac{\rho'(t_{0}+sd_{n}-u)-\rho'(t_{0}-u)}{sd_{n}}w_{n,1}(u;0)\,du,
\end{eqnarray*}
where $\tilde{c}_{n}=d_{n}^{-p+1}n^{-1}\sigma_{n,1}=c_{n}d_{n}\sigma_{n,1}/\sigma_{n,d_{n}}$. From this and Proposition 2, it is easily seen that
\begin{eqnarray*}
        \sup_{0\leq s\leq k}|I_{2}(s)|&\leq& (1+o(1))c_{n}d_{n}\frac{\sigma_{n,1}}{\sigma_{n,d_{n}}}k( \sup_{0\leq u\leq kd_{n}}|\rho'(u)|\\
        &&+\int_{0}^{t_{0}+kd_{n}}|d\rho'(u)|)\cdot\sup_{0\leq u\leq t_{0}}|w_{n,1}(u;0)|\\
        &=& c_{n}k d_{n}\frac{\sigma_{n,1}}{\sigma_{n,d_{n}}}\sup_{0\leq u\leq t_{0}}|w_{n,1}(u;0)|\Big{(}1+o(1)\Big{)}.
\end{eqnarray*}
Now
\begin{eqnarray}
        d_{n}\sigma_{n,1}/\sigma_{n,d_{n}}&=&O(d_{n}^{1/2}),\\
        \sup_{0\leq u\leq t_{0}}|w_{n,1}(u;0)|&=&O_{p}(1),\label{eq:PaCfyrkant}
\end{eqnarray}
for independent and weakly dependent data, which proves that $I_{2}$ is asymptotically negligible in these two cases. 
\par
On the other hand, for long range dependent data, we get 
\begin{eqnarray*}
        \frac{I_{2}(s)}{d_{n}^{-p+1}n^{-1}\sigma_{n}}&=&\frac{\rho(sd_{n})-\rho(0)}{d_{n}}\sigma_{n}^{-1}nG_{n}^{0}(t_{0})\\
        &&+\int_{0}^{t_{0}}\frac{\rho'(t_{0}+sd_{n}-u)-\rho'(t_{0}-u)}{d_{n}}\sigma_{n}^{-1}nG_{n}^{0}(u)\,du \\
      &=&\int \phi_n^{(2)}(s,t_0-u) \sigma_{n}^{-1}nG_{n}^{0}(u)\,du 
      \end{eqnarray*}
      with 
     \begin{eqnarray*}
      \phi_n^{(2)}(s,v)&=& \delta_{0}(v-t_0)\frac{\rho(sd_{n})-\rho(0)}{d_{n}}+1\{v\leq t_0\}\frac{\rho'(t_{0}+sd_{n}-u)-\rho'(t_{0}-u)}{d_{n}}
            \end{eqnarray*}
            Thus 
\begin{eqnarray*}
        &\stackrel{\cal L}{\rightarrow}& (\rho'(0)\frac{\eta_{r}(t_{0})}{r!}+\int\frac{\eta_{r}(u)}{r!}\,d\rho'(t_{0}-u))z_{r}
\end{eqnarray*}
on $D(-\infty,\infty)$ as $\tilde{c}_{n}\rightarrow 1$, by Lemma 3, Proposition 2 and the extended continuous mapping theorem, cf. $\!$Billingsley \cite{Billingsley}. Combining the weak convergence of $I_1$ and $I_2$ and noting that the same stochastic process $G_n^{0}$ occurs in the two terms $I_1,I_2$, the weak convergence of $I_1+I_2$ for long range dependent data follows.
\eop
\\
\\
\prf (Theorem 1(i))
We will apply Theorem 3 in Anevski and  H\"ossjer \cite{AneHo}, to prove the statement of the theorem. First, $d_{n}$ can be determined through
\begin{eqnarray*}
       &&\sigma_{n,d_{n}}^{2} \sim nd_{n}g(t_{0})\\
       &\Leftrightarrow&
       c_{n}\sim d_{n}^{-p}n^{-1}\sqrt{nd_{n}g(t_{0})}=d_{n}^{1/2-p}n^{-1/2}g(t_{0})^{1/2}\sim
       1\\
       &\Leftrightarrow&d_{n}\sim g(t_{0})^{1/(2p-1)}n^{-1/(2p-1)}.
\end{eqnarray*}
Next, we will establish ${\bf B4}-{\bf B8}$ in Anevski and  H\"ossjer \cite{AneHo}. As noted above ${\bf A2}$ implies ${\bf B5}$ in Anevski and  H\"ossjer \cite{AneHo}. We will establish ${\bf B6}$, which we restate here for completeness:
\bass
The function $y_{n}(s)=g_{n}(s)+\tilde{v}_{n}(s)$, with $g_{n}(s)=d_{n}^{-p}(x_{b,n}(t_{0}+sd_{n})-x_{b,n}(t_{0})-sd_{n}x_{b,n}'(t_{0}))$, satisfies the following: For every $\delta>0$ there are finite $0<\tau=\tau(\delta)$ and $0<\kappa=\kappa(\delta)$, such that 
\begin{eqnarray} 
\liminf_{n\rightarrow \infty} P(\inf_{|s|\geq \tau} (y_{n}(s)-\kappa |s|)>0)&>&1-\delta, \label{eq:PaC111}
\end{eqnarray} 
and given $\epsilon,\delta,\tilde{\tau}>0$, 
\begin{eqnarray} 
        &&\limsup_{n\rightarrow\infty} P(\inf_{\tilde{\tau}\leq s\leq c}\frac{y_{n}(s)}{s}-\inf_{\tilde{\tau}\leq s }\frac{y_{n}(s)}{s}>\epsilon)<\delta,\label{eq:PaC112}\\ 
        &&\limsup_{n\rightarrow\infty} P(\inf_{-c\leq s \leq -\tilde{\tau}}\frac{y_{n}(s)}{s}-\inf_{s \leq -\tilde{\tau} }\frac{y_{n}(s)}{s}<-\epsilon)<\delta, \label{eq:PaC113}
\end{eqnarray} 
for all large enough $c$. 
 
\eass
Let us first verify ${\bf A5}$ for $s>Cd_{n}^{-1}$ as follows: We have
\begin{eqnarray*}
  y_{n}(s)&=&d_{n}^{-p}(x_{n}(t_{0}+sd_{n})-x_{n}(t_{0})) -d_{n}^{1-p}sx_{b,n}'(t_{0})\\
  &=&d_{n}^{-p}(\int_{0}^{t_{0}+sd_{n}}\rho(t_{0}+sd_{n}-u)\,dG_{n}(u)-\int_{0}^{t_{0}}\rho(t_{0}-u)\,dG_{n}(u)) -d_{n}^{1-p}sF(t_{0})\\
  &\geq&d_{n}^{-p}\int_{0}^{t_{0}+sd_{n}}\rho(t_{0}+sd_{n}-u)\,dG_{n}(u)-d_{n}^{-p}\rho(t_{0})G_{n}(t_{0})-d_{n}^{1-p}sF(t_{0}),
\end{eqnarray*}
where the last inequality follows since $\rho$ is increasing. By the Glivenko-Cantelli theorem, for a given $\epsilon<(1-F(t_{0}))/3$ and $\delta>0$, it is possible to pick $M<\infty$ and $n_{0}<\infty$ so large that
\begin{eqnarray*}
        P(G_{n}(M)>1-\epsilon)&>&1-\delta,
\end{eqnarray*}
for all $n>n_{0}$. From $(\ref{eq:PaClimr2})$ it follows that there is a $C$ so large that
\begin{eqnarray*}
        |\frac{\rho(t)}{t}-1|&\leq &\epsilon \mbox{ for }t\geq t_{0}+\frac{C}{2},\\
        C&\geq &\max (2M,\epsilon^{-1}(M+\rho(t_{0})),\epsilon^{-1}t_{0}).
\end{eqnarray*}
Then, with probability at least $1-\delta$, we have
\begin{eqnarray*}
     y_{n}(s)&\geq& d_{n}^{-p}  \min_{t_{0}+sd_{n}-M\leq u\leq t_{0}+sd_{n}} \rho(u) \int_{0}^{M}dG_{n}(u)-d_{n}^{-p}\rho(t_{0})-d_{n}^{1-p}sF(t_{0})\\
     &= &d_{n}^{-p}\rho(t_{0}+sd_{n}-M)G_{n}(M)-d_{n}^{-p}\rho(t_{0})-d_{n}^{1-p}sF(t_{0})\\
     &\geq&d_{n}^{-p}(1-\epsilon)^{2}(t_{0}+sd_{n}-M)-d_{n}^{-p}\rho(t_{0})-d_{n}^{1-p}sF(t_{0})\\
     &=&d_{n}^{1-p}s((1-\epsilon)^{2}-F(t_{0}))+d_{n}^{-p}((1-\epsilon)^{2}(t_{0}-M)-\rho(t_{0}))\\
     &\geq&d_{n}^{1-p}s(1-2\epsilon-F(t_{0})) -d_{n}^{-p}(M+\rho(t_{0}))\\
     &=&d_{n}^{1-p}s(1-2\epsilon -F(t_{0})-\frac{M+\rho(t_{0})}{d_{n}s})\\
     &\geq &d_{n}^{1-p}s(1-2\epsilon -F(t_{0})-\epsilon)=(1-F(t_{0})-3\epsilon)sd_{n}^{1-p}.
\end{eqnarray*}
This proves $(\ref{eq:PaC111})$ for any $0<\kappa<1-F(t_{0})-3\epsilon$, since $d_{n}\downarrow 0$ as $n\rightarrow\infty$. Furthermore, since this lower bound for $y_{n}(s)/s$ goes to $\infty$ as $s\rightarrow\infty$, and since $y_{n}$ is bounded on compact intervals, it is clear that the second  infimum in $(\ref{eq:PaC112})$ is attained with a high probability for some small $s$, and thus $(\ref{eq:PaC112})$ holds, and $(\ref{eq:PaC113})$ is similar.
\par
If instead $s\leq Cd_{n}^{-1}$ we use  Proposition 1 in Anevski and  H\"ossjer \cite{AneHo} which states that it suffices to establish a slightly more restrictive condition than ${\bf A5}$: We show that, with our choice of $C$, given $\epsilon,\delta>0$ there exists a $\tau=\tau(\epsilon,\delta)>0$ such that
\begin{eqnarray}
  \limsup_{n\rightarrow\infty} P(\sup_{\tau\leq |s|\leq Cd_{n}^{-1}}\frac{|\tilde{v}_{n}(s)|}{s}>\epsilon)&<&\delta. \label{eq:PaC114}
\end{eqnarray}
However if $0\leq s\leq Cd_{n}^{-1}$ then
\begin{eqnarray}
       |I_{1}(s)|&\leq &c_{n} \rho(C)|w_{n,d_{n}}(s;t_{0})|,\label{eq:PaCI1b}\\
       |I_{2}(s)|&\leq& \tilde{c}_{n} s (\sup_{0\leq u\leq C}|\rho'(u)|+\int_{0}^{t_{0}+C}|d\rho'(u)|) \sup_{0\leq u\leq t_{0}} |w_{n,1}(u;0)|,\label{eq:PaCI2b}
\end{eqnarray}
so $(\ref{eq:PaC114})$ follows from Lemma 10 in Anevski and  H\"ossjer \cite{AneHo}, Proposition 2, $(\ref{eq:PaCfyrkant})$ and the fact that $\tilde{c}_{n}\rightarrow 0$. The case $-Cd_{n}^{-1}\leq s\leq 0$ is similar.
\par
 Assumption ${\bf B7}$ in Anevski and  H\"ossjer \cite{AneHo} holds by properties of Brownian motion, and ${\bf B4}$ follows by Lemma 4, with $w$ equal to $B/q(0)$. Assumption ${\bf B8}$ holds by the LIL for Brownian motion, cf. $\!$Shorack and Wellner \cite{ShorackWellner} and Note 2 in Anevski and  H\"ossjer \cite{AneHo}. Thus assumptions ${\bf B4}-{\bf B8}$ hold so that Theorem 3 in Anevski and  H\"ossjer \cite{AneHo} is in force implying that
\begin{eqnarray*}
        d_{n}^{-p+1}(\hat{F}_{n}(t_{0})-F(t_{0}))&\stackrel{\cal L}{\rightarrow}& T(A|s|^{p}+\frac{1}{q(0)}B(s))'(0),       
\end{eqnarray*}
as $n\rightarrow\infty$, with $A$ defined in ${\bf A2}$, and finally the theorem follows since
\begin{eqnarray*}
     T(A|s|^{p}+\frac{1}{q(0)}B(s))'(0)&\stackrel{\cal L}{=}& q(0)^{\frac{1-p}{p-1/2}}A^{\frac{1}{2p-1}} T(|s|^{p}+B(s))'(0),
\end{eqnarray*}
which can be derived using the self similarity of the Brownian motion.
\\
(Theorem 2(ii))
The proof is completely analoguous to the i.i.d. $\!$case and uses Lemma 2 instead of Lemma 1.
\eop
\\
\\
\prf (Theorem 2)
We have
\begin{eqnarray*}
          &&d_{n}^{-p+1}n^{-1}\sigma_{n}\sim d_{n}^{-p+1}n^{-1} n^{1-rd/2}l_{1}(n)^{1/2}\sim 1 \Leftrightarrow\\
&&d_{n}\sim n^{\frac{-rd}{2(p-1)}} l_{1}(n)^{\frac{1}{2(p-1)}}.
\end{eqnarray*}
According to Lemma 3 (with $\delta_{n}=d_{n}$), we must have
\begin{eqnarray*}
              \left\{ \begin{array}{lr}
                               \frac{rd}{2(p-1)}<\kappa_{1} , & \mbox{ if } \frac{1}{1+r}\leq d <\frac{1}{r}, \\
                                \frac{rd}{2(p-1)}<\kappa_{2} , & \mbox{ if } 0 < d <\frac{1}{1+r} ,
                                       \end{array} \right.
\end{eqnarray*}
and these conditions are seen to be equivalent to the regularity conditions  imposed on $p,r$ and $d$ in the theorem. 
\par
Condition ${\bf B4}$ follows from Lemma 4 and ${\bf B5}-{\bf B8}$ are straightforward to check, cf. $\!$Note 2 in Anevski and H\"ossjer for  ${\bf B8}$. Assumption ${\bf B6}$ (i.e. $\!{\bf A5}$) is essentially proved as in Theorem 1: For $s>Cd_{n}^{-1}$ the proof is similar to the proof of Theorem 1 (cf. $\!$Dehling and Taqqu \cite{DehlingTaqqu} for a Glivenko-Cantelli theorem for long range dependent data). For $0\leq s\leq Cd_{n}^{-1}$, Lemma 10 in Anevski and H\"ossjer \cite{AneHo}, equations $(\ref{eq:PaCI1b})$, $(\ref{eq:PaCI2b})$, $(\ref{eq:PaCfyrkant})$ and the fact that $c_{n}$ and $\tilde{c}_{n}$ converge to nonzero constants as $n\rightarrow\infty$ show that $(\ref{eq:PaC114})$ holds only for some $\epsilon>0$. However, this is sufficient, since $g_{n}(s)/s\rightarrow \infty$ as $s\rightarrow\infty$ when $p>1$, from the proof of Proposition 1 in Anevski and H\"ossjer \cite{AneHo}, and thus an application of Proposition 1 in Anevski and H\"ossjer \cite{AneHo} proves $(\ref{eq:PaC112})$ and $(\ref{eq:PaC113})$.
\par
Thus Theorem 3 in Anevski and  H\"ossjer \cite{AneHo} is in force and
\begin{eqnarray*}
        d_{n}^{-p+1}(\hat{F}_{n}(t_{0})-F(t_{0}))&\stackrel{\cal L}{\rightarrow}&T(A|s|^{p}+ C{z_{r}}s)'(0),
\end{eqnarray*}
as $n\rightarrow\infty$. From Lemma 1 in Anevski and  H\"ossjer \cite{AneHo} it follows that
\begin{eqnarray*}
T(A|s|^{p}+Cz_{r}s)'(0)&=&(A|s|^{p}+Cz_{r}s)'(0)=Cz_{r},
\end{eqnarray*}
 which ends the proof. 
\eop\\ \\
\prf (Theorem 3(i))
First note that the rescaled process can be written as 
\begin{eqnarray*}
\tilde{v}_{n}(s;t_{0})&=&\hat{I}_{1}(s)+\hat{I}_{2}(s),
\end{eqnarray*}
with
\begin{eqnarray*}
        \hat{I}_{1}(s)&=&d_{n}^{-p}\int_{t_{0}}^{t_{0}+sd_{n}} \rho(t_{0}+sd_{n}-u)\,d\hat{G}_{n}^{0}(u),\\
        \hat{I}_{2}(s)&=& d_{n}^{-p}\int_{0}^{t_{0}} (\rho(t_{0}+sd_{n}-u)-\rho(t_{0}-u))\,d\hat{G}_{n}^{0}(u),
\end{eqnarray*}
if $s>0$ and $1<p<\infty$. When $s<0$ we obtain similar expressions for $\hat{I}_{1}(s)$ and $\hat{I}_{2}(s)$, cf. $\!$the proof of Lemma 4.
\par
Notice that $x_{b,n}(t)=\int \bar{F}(t-u)k(u/h)\,du/h$ is convex since $\bar{F}$ is. We will mimic the proof of Theorem 1, replacing $w_{n,d_{n}}$ by $\hat{w}_{n,d_{n}}$. In particular, with the choice $h=an^{-1/(2p-1)}=d_{n}$, we obtain
\begin{eqnarray*}
       c_{n}&=&d_{n}^{-p}n^{-1}\hat{\sigma}_{n,d_{n}}=d_{n}^{-p}n^{-1}{\sigma}_{n,d_{n}}c(k,w_{n,d_{n}})\\
       &=&a^{-p}n^{\frac{p}{2p-1}}n^{-1}(n^{1-\frac{1}{2p-1}}g(t_{0}))^{1/2} c(k,w_{,d_{n}})\\
       &=&a^{-p}g(t_{0})^{1/2}c(k,w_{,d_{n}})\\
       &\rightarrow& a^{-p}g(t_{0})^{1/2}c(k,B)=:c,
\end{eqnarray*}
and thus
\begin{eqnarray*}
       \tilde{v}_{n}(s;t_{0})&\stackrel{\cal L}{\rightarrow}& \frac{c}{q(0)}W(s),
\end{eqnarray*}
as $n\rightarrow\infty$, similarly to the proof of Lemma 4.
Furthermore ${\bf A4}$ implies ${\bf B5}$, Lemma 8 in Anevski and  H\"ossjer \cite{AneHo} shows that  $\hat{w}_{n,d_{n}}$ satisfies ${\bf B6}$ in Anevski and  H\"ossjer \cite{AneHo} if $w_{n,d_{n}}$ does, and the rest of the proof is similar to the proof of Theorem 1 if we replace $w_{n,d_{n}}$ by $\hat{w}_{n,d_{n}}$. To prove ${\bf B8}$ note that since $k'$ exists $\tilde{v}$ is differentiable and thus from Note 2 in Anevski and H\"ossjer \cite{AneHo}, ${\bf B8}$ follows.\\
(Theorem 3(ii))
Follows from the proof of Theorem 1 and 3(i).
\eop
\\
\\
The reason why we have to use ${\bf A4}$ instead of ${\bf A2}$ is that in general ${\bf A2}$  does not imply ${\bf B5}$: For assuming that ${\bf A2}$ holds, we have
\begin{eqnarray*}
     &&x_{b,n}(t_{0}+sd_{n})-x_{b,n}(t_{0})-sd_{n}x_{b,n}'(t_{0}) \\
     &=&\frac{1}{h}\int (\bar{F}(t_{0}+sd_{n}-u)-\bar{F}(t_{0}-u)-sd_{n}F(t_{0}-u))k(\frac{u}{h})\,du\\
      &=&\frac{1}{h}\int (\bar{F}(t_{0})+(sd_{n}-u){F}(t_{0})+A|sd_{n}-u|^{p}-\bar{F}(t_{0})+u{F}(t_{0})-A|u|^{p})k(\frac{u}{h})\,du\\
      &&-\frac{sd_{n}}{h}\int F(t_{0}-u)k(\frac{u}{h})\,du +o(d_{n}^{p})\\
      &=&\frac{A}{h}\int (|sd_{n}-u|^{p}-|u|^{p})k(\frac{u}{h})\,du+sd_{n}F(t_{0})-\frac{sd_{n}}{h}\int F(t_{0}-u)k(\frac{u}{h})\,du +o(d_{n}^{p})\\
      &=&\frac{A}{h}\int (|sd_{n}-u|^{p}-|u|^{p})k(\frac{u}{h})\,du+\frac{sd_{n}}{h}\int (F(t_{0})-F(t_{0}-u))k(\frac{u}{h})\,du +o(d_{n}^{p}),
\end{eqnarray*}
if $\int k(u)u\,du=0$, which is not possible to simplify to $A|sd_{n}|^{p}+o(s_{n}^{p})$ other than for $p=2$. However, in the case $p=2$, we have $\hat{A}=A$ and we can use ${\bf A2}$.

\renewcommand\thesection{\arabic{section}}

\bibliography{referencefile}
\end{document}